\documentclass[11pt]{amsart}
\usepackage[T1]{fontenc}
\usepackage{lmodern,amsmath,amssymb,amsthm,mathtools}
\usepackage[expansion=false]{microtype}
\usepackage{tikz}
\usepackage[hidelinks]{hyperref}
\hypersetup{pdftitle={On the Modularity of Eulerian Series},
 pdfauthor={Ken Ono},pdfsubject={Direct proofs of two modular transformation laws},
 pdfkeywords={Durfee squares, Rogers-Ramanujan identities, Dedekind eta-function, partitions}}
\newcommand{\SL}{\mathrm{SL}_2(\ZZ)}
\newcommand{\bF}{\mathbf{F}}
\newcommand{\colvec}[2]{\begin{pmatrix}#1\\#2\end{pmatrix}}
\newcommand{\Gs}{\mathcal S}
\newcommand{\qb}[2]{\genfrac{[}{]}{0pt}{}{#1}{#2}}
\calclayout
\numberwithin{equation}{section}
\newtheorem{theorem}{Theorem}[section]
\newtheorem{lemma}[theorem]{Lemma}
\newtheorem{proposition}[theorem]{Proposition}

\newtheorem*{problemstatement}{\problemheading}
\newenvironment{problem}[1]
  {\def\problemheading{#1}\begin{problemstatement}}
  {\end{problemstatement}}
\theoremstyle{remark}
\newtheorem*{remark}{Remark}
\newcommand{\HH}{\mathbb H}
\newcommand{\ZZ}{\mathbb Z}
\newcommand{\RR}{\mathbb R}
\newcommand{\CC}{\mathbb C}
\DeclareMathOperator{\arsinh}{arsinh}
\newcommand{\refdoi}[2]{\href{https://doi.org/#1}{#2}}
\definecolor{squarefill}{RGB}{104,146,165}
\definecolor{rightfill}{RGB}{218,194,151}
\definecolor{lowerfill}{RGB}{221,231,234}
\definecolor{cellrule}{RGB}{44,57,66}
\newcommand{\partpiece}[2]{%
  \foreach \rowlength [count=\rowidx from 0] in {#1}{%
    \foreach \colidx in {1,...,\rowlength}{%
      \path[draw=cellrule,fill=#2,line width=.35pt]
        (\colidx-1,\rowidx) rectangle (\colidx,\rowidx+1);}}}

\begin{document}
\lefthyphenmin=2 \righthyphenmin=3

\title{On the Modularity of Eulerian Series}
\author{Ken Ono}
\address{Axiom Math\\124 University Avenue\\Palo Alto, CA 94301}
\email{\href{mailto:ken@axiommath.ai}{ken@axiommath.ai}}
\date{}

\begin{abstract}
The Durfee square identity for \(p(n)\) and the two
Rogers--Ramanujan identities, among the most celebrated in the theory of partitions, express three Eulerian series as
infinite products. Up to powers of \(q\), the first is the Fourier
expansion of a weight $-1/2$ modular form,
and the other two form a vector-valued modular function. The shape of the infinite products
explains their modularity. In 2003, Andrews asked for a direct
proof of modularity from the Durfee square sum. The analogous Ehrenpreis--Andrews
problem for the Rogers--Ramanujan series dates to the 1970s. We solve both problems by adapting, via combinatorics, a method that
Bringmann and the author applied to the mock theta functions arising from Dyson's ranks.
In place of a contour integral, we use the symmetry of the determinant
of a discrete Laplacian on a finite rectangular lattice. Interchanging
the two lattice directions realizes the modular substitution
\(\tau\mapsto-1/\tau\). Averaging over the
boundary conditions leads to a direct proof of the modularity of
the Durfee square series. Conveniently, two choices of these
same boundary conditions, together with the Durfee result, yield
the full vector-valued modularity of the Rogers--Ramanujan series. These results have been formalized in Lean by AxiomProver.
\end{abstract}
\maketitle

\section{Introduction and statement of results}\label{sec:intro}

In his last letter to Hardy, dated January~12, 1920, Ramanujan
\cite{LastLetter} gave two examples of series admitting ``a very neat
and closed exponential form'' as \(q\) approaches \(1\). His example
(A) was the Durfee square Eulerian series
\begin{equation}\label{eq:durfee}
 P(q):= 1+\frac{q}{(1-q)^2}
       +\frac{q^4}{(1-q)^2(1-q^2)^2}+\cdots
 =1+\sum_{n=1}^\infty\frac{q^{n^2}}{(1-q)^2\cdots(1-q^n)^2}.
\end{equation}
In (B) the numerators are unchanged, but each denominator factor
occurs once. This gives the first of the two celebrated
Rogers--Ramanujan series. For \(|q|<1\), the first Rogers--Ramanujan
identity is
\begin{equation}\label{eq:G}
 G(q):= 1+\sum_{n=1}^\infty\frac{q^{n^2}}{(1-q)\cdots(1-q^n)}
      =\prod_{m=0}^\infty\frac{1}{(1-q^{5m+1})(1-q^{5m+4})},
\end{equation}
and the second is
\begin{equation}\label{eq:H}
 H(q):= 1+\sum_{n=1}^\infty\frac{q^{n^2+n}}{(1-q)\cdots(1-q^n)}
      =\prod_{m=0}^\infty\frac{1}{(1-q^{5m+2})(1-q^{5m+3})}.
\end{equation}
Series of this shape, whose summands are quotients of powers of \(q\) by
products of factors \(1-q^j\), are called {\it Eulerian series}.

All three Eulerian series are modular after multiplying by suitable powers of \(q\).
To make this precise, we let
\(\HH:=\{\tau \in\CC:\operatorname{Im}\tau>0\}\) denote the upper half-plane,
and throughout we let \(q:=e^{2\pi i\tau}\) for \(\tau\in\HH\), so that \(|q|<1\).
The modular group \(\SL\) of integer matrices with determinant one acts on \(\HH\) by
\[
 \gamma\tau:=\frac{a\tau+b}{c\tau+d}
 \qquad\text{for }\gamma=\begin{pmatrix}a&b\\c&d\end{pmatrix}\in \SL.
\]
It is generated (for example, see \cite[Ch.~2]{Apostol}) by the two matrices
\[
 T:=\begin{pmatrix}1&1\\0&1\end{pmatrix}\qquad {\text {\rm and}} \qquad
 S:=\begin{pmatrix}0&-1\\1&0\end{pmatrix},
\]
which act by \(T\tau=\tau+1\) and \(S\tau=-1/\tau\). Loosely speaking, a
holomorphic function on \(\HH\) is {\it modular} if it transforms in a prescribed
way under this action. In view of these generators, it suffices to describe
its behavior under translation and inversion.
Ramanujan's examples illustrate two versions of this notion.
The transformation of (A) involves a square root, while that of
(B) involves a vector formed from $G(q)$ and $H(q)$. In each case, we seek to explain this modularity
from the summands (i.e. the sums in \eqref{eq:durfee}, \eqref{eq:G} and \eqref{eq:H}) defining these Eulerian $q$-series.

We begin with example (A), which is the generating function for the partition function.
Let \(p(n)\) denote the number of partitions of \(n\), with
\(p(0):=1\). Counting partitions by the side of their Durfee
square, or by the multiplicities of their parts, gives the identity
\begin{equation}\label{eq:euler}
P(q)=\sum_{n\ge0}p(n)q^n=\prod_{j\ge1}\frac{1}{1-q^j},
\end{equation}
and we recall the first of these counts in Section~\ref{sec:pictures}. This identity relates
\(P\) to Dedekind's eta-function. Namely, if we let
\[
 \eta(\tau):= q^{1/24}\prod_{j\ge1}(1-q^j)\qquad {\text {\rm and}} \qquad
 E(\tau):= q^{-1/24}P(q),
\]
then \eqref{eq:euler} asserts that \(E(\tau)=1/\eta(\tau)\).

For the two generators of \(\SL\), Dedekind's transformation laws
\cite[Ch.~3]{Apostol} are
\begin{equation}\label{eq:eta}
 \eta(\tau+1)=e^{\pi i/12}\eta(\tau)\qquad {\text {\rm and}}
\qquad  \eta(-1/\tau)=\sqrt{-i\tau}\,\eta(\tau),
\end{equation}
where the square root is positive when \(\tau\) is on the positive imaginary axis.
The first identity follows at once from the factor \(q^{1/24}\).
The second is much deeper.
Together they make \(\eta\) a modular form of weight \(1/2\), and so
\(E\) is a modular form of weight \(-1/2\). 

In 2003,  Andrews \cite[\S6, pp.~398--399]{AndrewsInterface} asked
for a proof of \eqref{eq:eta} that stems from the Durfee square expansion \eqref{eq:durfee} for $P.$ In his
words, ``The catch in this problem is the single word
`directly.\textquoteright\textquotedblright{}

\begin{problem}{Andrews's Problem}
Derive the inversion formula for \(P\) directly from the sum
in \eqref{eq:durfee}, without invoking Dedekind's transformation law for $\eta(\tau).$
\end{problem}

Our first theorem derives both transformations directly from the Durfee summands.

\begin{theorem}\label{thm:durfee}
If \(P\) is given by \eqref{eq:durfee} and \(E(\tau)= q^{-1/24}P(q)\),
then for every \(\tau\in\HH\) we have
\begin{equation}\label{eq:scalar}
 E(\tau+1)=e^{-\pi i/12}E(\tau)\qquad {\text {\rm and}} \qquad
 E(-1/\tau)=\frac{E(\tau)}{\sqrt{-i\tau}},
\end{equation}
where the holomorphic square root is positive for \(\tau=it\), with \(t>0\).
\end{theorem}

\begin{remark}
Taking reciprocals recovers \eqref{eq:eta}. For \(P\) itself, inversion takes the form\footnote{In
\cite[(6.2)]{AndrewsInterface} the base of the exponential should
be \(e\) in place of \(q\).}
\begin{equation}\label{eq:inversion}
 P(e^{2\pi i\tau})=\sqrt{-i\tau}\,
 \exp\!\left(\frac{\pi i}{12}\left(\tau+\frac1\tau\right)\right)
 P(e^{-2\pi i/\tau}).
\end{equation}
\end{remark}

We now turn to the analogous problem for the Rogers--Ramanujan series. L.~J.~Rogers proved the identities \eqref{eq:G} and \eqref{eq:H} in 1894 \cite{Rogers}.
Ramanujan rediscovered them independently, and Schur
\cite{Schur} proved them by finite recurrences in 1917.
We make use of  the normalizations
\begin{equation}\label{eq:F}
 g(\tau):= q^{-1/60}G(q)\qquad {\text {\rm and}} \qquad
 h(\tau):= q^{11/60}H(q)
\end{equation}
to form the column vector
\[
 \bF(\tau):=\colvec{g(\tau)}{h(\tau)}.
\]

The classical transformation law for these functions takes the form
\begin{equation}\label{eq:representation}
 \bF(\gamma\tau)=\rho(\gamma)\bF(\tau)\qquad(\gamma\in\SL),
\end{equation}
where \(\rho\colon\SL\to\mathrm{GL}_2(\CC)\) is a group homomorphism. A vector of holomorphic functions on \(\HH\)
with this property, whose components have expansions in powers of
\(q^{1/60}\) with only finitely many negative exponents, is called a
{\it weakly holomorphic vector-valued modular function} of weight zero
for \(\SL\). Translation acts diagonally, while inversion takes
each component into a linear combination of both.
Classically, one derives \eqref{eq:representation} from the infinite products.
Indeed, by Jacobi's triple product identity, \(g\) and \(h\) are
quotients of theta series by \(\eta\), and their
modularity follows from the theory of theta functions.

Predating Andrews's question about the modularity of the Durfee generating series, we have the analogous problem of Ehrenpreis and Andrews (see \cite{Andrews75}, \cite{AndrewsAskey}, \cite{Askey}) for the Rogers--Ramanujan series.
Proving a suitable infinite product identity is one way to recognize modularity.
How can we recognize modularity if no infinite product is known? In 1993,
Ehrenpreis \cite[\S3]{Ehrenpreis} studied this question for series of Rogers--Ramanujan type. On the
very page on which Andrews stressed the word ``directly,'' he
quoted Ehrenpreis on ``why automorphicity is difficult to prove''
\cite[p.~399]{AndrewsInterface}. 

\begin{problem}{The Ehrenpreis--Andrews Problem}
Determine the matrices \(\rho(S)\) and \(\rho(T)\) in
\eqref{eq:representation} directly from the two sums in
\eqref{eq:G} and \eqref{eq:H}, without invoking the Rogers--Ramanujan
product identities or assuming any modular transformation law.
\end{problem}

In \cite{OnoModularity}, the author obtained a solution, together with a general
criterion for the modularity of vectors of \(q\)-series based on $q$-differential equations and monodromy. Here we give a
different and much simpler solution, which is self-contained. It makes use of
the finite alternating sums that arise in Schur's proof \cite{Schur}, but not
of the product identities themselves. In fact, the product identities follow as a
by-product (see Section~\ref{sec:schur}).
Theorem~\ref{thm:durfee}, which we prove directly from the Durfee summands, and the symmetry of the determinant
behind it supply the only modular input for the solution.
We emphasize that we never invoke the modularity of an infinite product or of a theta function.
Schur's formula is an identity between polynomials, and the inversion formula for the theta series that
arise in the limit, which is classically obtained by Poisson summation, is here a consequence of the same
symmetry (see Lemma~\ref{lem:shift}). We derive the exponents in \eqref{eq:F} and all four entries
of \(\rho(S)\) from the summands. For convenience, we let \(\zeta_m:= e^{2\pi i/m}\).

\begin{theorem}\label{thm:RR}
The vector \(\bF\) defined by \eqref{eq:F} is a weakly holomorphic
vector-valued modular function of weight zero for \(\SL\).
More precisely, for every \(\tau\in\HH\) we have
\[
 \bF(\tau+1)=D\,\bF(\tau)\qquad {\text {\rm and}} \qquad
 \bF(-1/\tau)=\Gs\,\bF(\tau),
\]
where the matrices \(D=\rho(T)\) and \(\Gs=\rho(S)\) are given by
\[
 D:=\begin{pmatrix}\zeta_{60}^{-1}&0\\0&\zeta_{60}^{11}\end{pmatrix}
 \qquad {\text {\rm and}} \qquad
 \Gs:=\frac{2}{\sqrt5}
 \begin{pmatrix}
 \sin(2\pi/5)&\sin(\pi/5)\\
 \sin(\pi/5)&-\sin(2\pi/5)
 \end{pmatrix}.
\]
\end{theorem}

The idea behind these proofs stems from the author's work
with Bringmann \cite{BringmannOno} on the generating function for Dyson's rank.
To describe it, we let \((z;q)_n:=\prod_{j=0}^{n-1}(1-zq^j)\), where the empty
product is \(1\), and we abbreviate \((q)_n:=(q;q)_n\).
For \(|w|=1\), this generating function is the Eulerian series
\begin{equation}\label{eq:rank}
 R(w;q):=\sum_{n\ge0}\frac{q^{n^2}}{(wq;q)_n(w^{-1}q;q)_n}.
\end{equation}
For roots of unity \(w\ne1\) of odd order, Bringmann and the
author determined its modular transformation properties.
Suitably normalized, these specializations are mock theta functions, that is, they are
the holomorphic parts of harmonic Maass forms of weight \(1/2\).
In the proof of \cite[Theorem~2.2]{BringmannOno}, a single contour
integral is evaluated in two ways, and comparing the two evaluations
gives the behavior under inversion. At \(w=1\) the series in \eqref{eq:rank}
is precisely the Durfee square series \(P(q)\) in \eqref{eq:durfee}.
However, the argument for nontrivial roots
of unity does not cover this case. A direct proof of inversion
at \(w=1\) would answer Andrews's question.

Here we adapt the idea of
evaluating a single quantity in two ways to this missing case.
The resulting construction replaces the contour integral by the
determinant of a discrete Laplacian on a finite rectangular lattice.

Here we sketch the idea. We consider the Laplacian on an
\(N\)-by-\(M\) rectangular lattice of aspect ratio \(t:=M/N\), with boundary
conditions that depend on two real parameters. Interchanging the two sides of the rectangle
replaces \(t\) by \(1/t\), realizing the substitution \(S(it)=i/t\),
and the determinant is unchanged by this interchange.
After normalization and after taking the limit, the determinant becomes an
explicit function built from the Durfee summands! Then averaging over the
boundary conditions gives \(E(it)^2/\sqrt{2t}\). The symmetry of the
determinant gives Theorem~\ref{thm:durfee}. 

For the second
problem on the Rogers--Ramanujan series, Schur's recurrence singles out two choices of boundary
conditions. Dividing the corresponding limits by the average
removes a common factor. Theorem~\ref{thm:durfee} then supplies
exactly the factor needed to recover the vector transformation.

This paper is organized as follows. In Section~\ref{sec:pictures}, we recall the
combinatorial meaning of the three Eulerian series. In Section~\ref{sec:coeff},
we use the Durfee summands to construct a function of two variables, and we
express its mean square in terms of \(E(it)\). In Section~\ref{sec:finite} we
introduce the lattice determinant, and in Section~\ref{sec:limit} we compute
its limit and prove Theorem~\ref{thm:durfee}. In Section~\ref{sec:schur}, we
recall Schur's recurrence, which identifies the boundary conditions that are
relevant for \(G\) and \(H\), and in Section~\ref{sec:rr} we prove
Theorem~\ref{thm:RR}.

\section{Durfee squares and partitions with prescribed gaps}\label{sec:pictures}

Here we recall the partition-theoretic meaning of the three
Eulerian series. These facts are classical, and we will use the gap conditions in
Section~\ref{sec:gaps} to supply the initial conditions of Schur's recurrence in
Section~\ref{sec:schur}. 
The Durfee square series is
\begin{equation}\label{eq:three}
 P(q)=\sum_{n\ge0}\frac{q^{n^2}}{(q)_n^2},
\end{equation}
and the two Rogers--Ramanujan series are
\begin{equation}\label{eq:GH}
 G(q)=\sum_{n\ge0}\frac{q^{n^2}}{(q)_n}\qquad {\text {\rm and}} \qquad
 H(q)=\sum_{n\ge0}\frac{q^{n(n+1)}}{(q)_n}.
\end{equation}

\subsection{Durfee squares}
We explain why \(P(q)\) is the generating function for
\(p(n)\). A {\it partition} of \(m\) is a nonincreasing sequence of positive
integers with sum \(m\). Draw its parts as left-justified rows of
cells. The largest square in the upper left corner of this
\emph{Ferrers diagram} is the \emph{Durfee square}.

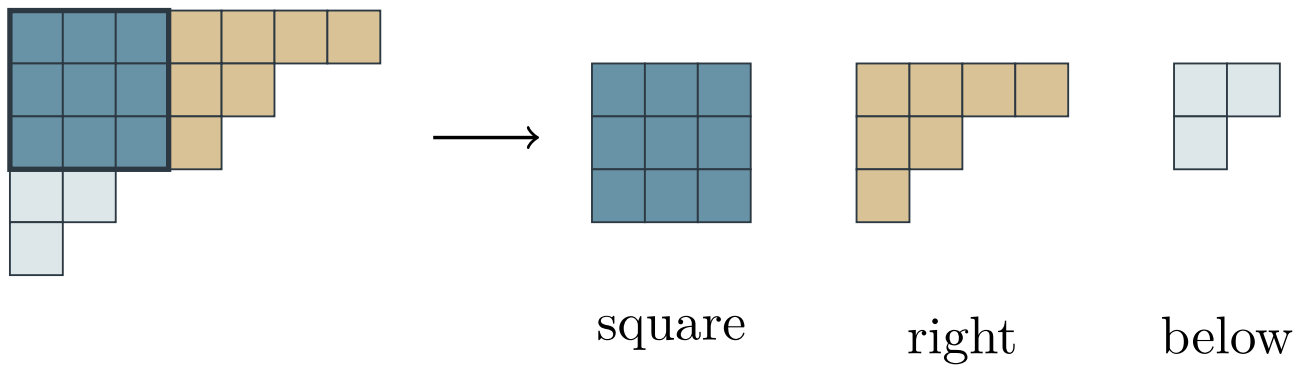
\begin{figure}[htbp]
\centering
\begin{tikzpicture}[x=.35cm,y=-.35cm,font=\small]
  \partpiece{3,3,3}{squarefill}
  \begin{scope}[shift={(3,0)}]\partpiece{4,2,1}{rightfill}\end{scope}
  \begin{scope}[shift={(0,3)}]\partpiece{2,1}{lowerfill}\end{scope}
  \draw[cellrule,line width=1pt] (0,0) rectangle (3,3);
  \draw[->,line width=.65pt] (8,2.4)--(10,2.4);
  \begin{scope}[shift={(11,1)}]\partpiece{3,3,3}{squarefill}
    \node[anchor=north] at (1.5,4.4){square};\end{scope}
  \begin{scope}[shift={(16,1)}]\partpiece{4,2,1}{rightfill}
    \node[anchor=north] at (2,4.4){right};\end{scope}
  \begin{scope}[shift={(22,1)}]\partpiece{2,1}{lowerfill}
    \node[anchor=north] at (1,4.4){below};\end{scope}
\end{tikzpicture}
\caption{The partition \((7,5,4,2,1)\) of \(19\) and its three
pieces. Reading the two pieces outside the square by rows gives
\((4,2,1)\) and \((2,1)\), so that \(19=3^2+7+3\).}
\label{fig:durfee}
\end{figure}

In general, for a Durfee square of side \(n\), every column on
the right has height at most \(n\), and every row below has
length at most \(n\), since a longer row would complete a square of
side \(n+1\). Conversely, any multiset of such columns and any
multiset of such rows determine a unique partition. To form it, we attach the
columns in nonincreasing order of height and the rows in
nonincreasing order of length.

We now count. For each \(1\le j\le n\), the columns of height \(j\) contribute
\(1+q^j+q^{2j}+\cdots=(1-q^j)^{-1}\) to the generating function.
Independently, the rows of length \(j\) contribute the same factor.
The square accounts for \(q^{n^2}\), and so summing over \(n\) gives
the series in \eqref{eq:three}, where the term \(n=0\) counts the
empty partition. 

\subsection{Partitions with gaps}\label{sec:gaps}
We now turn to \(G\) and \(H\), where only one of the two factors
\((q)_n\) remains in the denominators. These series count partitions whose
parts are far apart. To see this, we fix \(n\ge0\) and we consider a partition
\(\lambda_1>\lambda_2>\cdots>\lambda_n\ge1\) into exactly \(n\) parts in
which consecutive parts differ by at least two. We say that such a
partition has {\it gaps at least two}. The smallest example is
\((2n-1,2n-3,\ldots,1)\), which is a partition of \(n^2\). Subtracting it
part by part, we let
\[
 r_i:=\lambda_i-(2n-2i+1)\qquad(1\le i\le n).
\]
The gap condition on \(\lambda\) is equivalent to the inequalities
\(r_1\ge r_2\ge\cdots\ge r_n\ge0\), and every such sequence arises from
exactly one \(\lambda\).

The nonzero \(r_i\) form a partition into at most
\(n\) parts. Reading its Ferrers diagram by columns, we see that such
partitions correspond to partitions into parts of size at most \(n\), which
have generating function \(1/(q)_n\). Therefore \(q^{n^2}/(q)_n\) is the
generating function for partitions into exactly \(n\) parts with gaps at
least two. Summing over \(n\), we find that \(G(q)\) is the generating
function for all partitions with gaps at least two.

For \(H\), the extra factor \(q^n\) in \eqref{eq:GH} adds one to each \(r_i\), which is
equivalent to requiring that \(\lambda_n\ge2\). Hence \(H(q)\) is the generating
function for partitions with gaps at least two and no part equal to one.
For example, the partition \((11,6,2)\) is counted by both series, whereas
\((9,5,1)\) is counted only by \(G\). These two descriptions
will give the initial values in Schur's recurrence.

\section{Laurent coefficients and their mean square}\label{sec:coeff}

The modularity of \(E\) arises from a function of two variables rather
than from \(P\) itself. Here we construct this function from the
Durfee summands. The starting point is the observation that, for
\(0<q<1\), the \(n\)-th Durfee summand is the square of
\[\frac{(-1)^n q^{n^2/2}}{(q)_n}.\]
We form the generating series \(A_q(z)\) of
these signed square roots, and we multiply it by the same series with the
variable inverted. The constant term of the product \(L_q(z)\) is then the sum of the squares
of these coefficients, which is \(P(q)\), and it turns out that every other Laurent coefficient is a
multiple of \(P(q)\) as well (see Lemma~\ref{lem:coeff}). We then integrate
\(|L_q|^2\) over an annulus against a suitable weight, and we find that this
mean square is \(E(it)^2/\sqrt{2t}\) (see Lemma~\ref{lem:average}).

Throughout, we assume that \(0<q<1\). We shall repeatedly use
the fact that the products \((q)_n\) are then bounded below by a positive
constant that is independent of \(n\). Indeed, they decrease to the infinite
product \(\prod_{j\ge1}(1-q^j)\), which is positive because \(\sum_{j\ge1}q^j\) converges.

\subsection{Durfee rectangles}
We first require a variation of the Durfee square series in which the two
factors in each denominator have different lengths. In the next subsection
it will give all of the Laurent coefficients of \(L_q\) at once.
We prove it by a direct manipulation of the summands.

\begin{lemma}\label{lem:rect}
If \(0<q<1\) and \(k\ge0\) is an integer, then
\begin{equation}\label{eq:rect}
 \sum_{n\ge0}\frac{q^{n(n+k)}}{(q)_n(q)_{n+k}}=P(q).
\end{equation}
\end{lemma}

\begin{proof}
For \(k=0\) this is the Durfee square series \eqref{eq:three}.
Therefore, it suffices to prove that the sum is independent of \(k\).
To this end, we let
\[
 u_{n,k}:=\frac{q^{n(n+k)}}{(q)_n(q)_{n+k}}.
\]
We claim that
\begin{equation}\label{eq:urec}
 u_{n,k+1}=q^nu_{n,k}+(1-q^{n+1})u_{n+1,k}.
\end{equation}
Indeed, the definition gives the two quotients
\[
 \frac{q^nu_{n,k}}{u_{n,k+1}}=1-q^{n+k+1}\qquad {\text {\rm and}} \qquad
 \frac{(1-q^{n+1})u_{n+1,k}}{u_{n,k+1}}=q^{n+k+1},
\]
which sum to one. We now sum \eqref{eq:urec} over \(n\ge0\). The
terms are positive, and the series converge because \(u_{n,k}\) is at most a
constant multiple of \(q^{n^2}\). Therefore, we may shift the index
in the second sum to obtain
\[
 \sum_{n\ge0}u_{n,k+1}
   =\sum_{n\ge0}q^nu_{n,k}+\sum_{n\ge1}(1-q^n)u_{n,k}
   =\sum_{n\ge0}u_{n,k}.
\]
Here the coefficient of \(u_{n,k}\) is \(q^n+(1-q^n)=1\) for \(n\ge1\),
and it is \(1\) for \(n=0\).
\end{proof}

\begin{remark}
Identity \eqref{eq:rect} also has a combinatorial proof. Instead of the Durfee
square, one chooses the largest \(n\)-by-\((n+k)\) rectangle that fits in
the upper left corner of the Ferrers diagram, and the counting argument
of Section~\ref{sec:pictures} gives the summands in \eqref{eq:rect}.
Sudler~\cite{Sudler} uses this decomposition in his proof of
Jacobi's triple product identity.
\end{remark}

\subsection{The Laurent series \texorpdfstring{$L_q$}{L\_q}}
We now introduce the function of two variables; it is the product of two
copies of a single series \(A_q\), one in the variable \(z\) and one in
\(1/z\). The purpose of this subsection is to compute its Laurent
coefficients, and to express \(A_q\) as an infinite product.
For \(z\in\CC\), we let
\begin{equation}\label{eq:A}
 A_q(z):=\sum_{n\ge0}\frac{(-1)^n q^{n^2/2}}{(q)_n}z^n,
\end{equation}
and for \(z\ne0\) we let
\begin{equation}\label{eq:L}
 L_q(z):= A_q(z)A_q(1/z).
\end{equation}
The coefficient of \(z^k\) in \(L_q(z)\) pairs the terms of \(A_q\) whose indices differ
by \(k\), exactly as in the rectangle identity \eqref{eq:rect}.
The next lemma makes this precise. It is a form of Jacobi's triple product identity in which
the constant term retains its Durfee square expansion
\cite{Sudler}. Here \([z^k]L_q\) denotes the coefficient of \(z^k\) in the
Laurent expansion of \(L_q(z)\).
The alternating signs in \(A_q\) give the factors
\(1-zq^{j+1/2}\) that we shall encounter in the determinant.

\begin{lemma}\label{lem:coeff}
If \(0<q<1\), then the following are true.
\begin{enumerate}
\item For \(z\in\CC\), we have
\[
 A_q(z)=\prod_{j\ge0}(1-zq^{j+1/2}).
\]
\item For every integer \(k\), we have
\begin{equation}\label{eq:H-coeff}
 [z^k]L_q(z)=(-1)^k q^{k^2/2}P(q).
\end{equation}
\end{enumerate}
\end{lemma}

\begin{proof}
We first address convergence. Since the products \((q)_n\) are bounded
below, the factor \(q^{n^2/2}\) ensures that \(A_q\) converges absolutely
and uniformly on every closed disk. On any closed annulus
\(0<r\le |z|\le R<\infty\), we may therefore multiply the series for
\(A_q(z)\) and \(A_q(1/z)\) term by term and collect like powers of
\(z\).

To prove (1), we let \(c_n:=[z^n]A_q(z)\).
The definition gives \((1-q^n)c_n=-q^{n-1/2}c_{n-1}\) for \(n\ge1\).
Comparing coefficients of \(z^n\), we find that this recurrence is equivalent to the functional equation
\[
 A_q(z)=(1-zq^{1/2})A_q(qz).
\]
Iterating this relation \(m\) times
produces the first \(m\) factors of the claimed product, followed by
\(A_q(q^mz)\), which tends to \(A_q(0)=1\) as \(m\to\infty\).

To prove (2), we first let \(k\ge0\). The terms that contribute to \([z^k]L_q\) have indices
\(n+k\) and \(n\). Their signs multiply to \((-1)^k\), and their
exponents of \(q\) add to \(k^2/2+n(n+k)\). After removing the common
factor \((-1)^kq^{k^2/2}\), the remaining sum is precisely the left-hand side
of \eqref{eq:rect}, and so Lemma~\ref{lem:rect} gives the claim. The symmetry \(L_q(z)=L_q(1/z)\) gives the
coefficients with negative indices.
\end{proof}

\subsection{A weighted mean square}
We now restrict \(L_q\) to the annulus \(q^{1/2}\le |z|\le q^{-1/2}\), and we
compute its mean square.
Two operations on the Laurent series will be
important. Integration over a circle eliminates the cross terms in
the squared modulus. Varying the radius then converts the sum
over the Laurent indices into a single Gaussian integral.

To set this up, for \(t>0\) we let \(q:= e^{-2\pi t}\), which corresponds to
\(\tau=it\). We describe the points of the annulus by two real parameters \(0\le a,b\le1\),
where \(a\) determines the radius and \(b\) the angle. Namely, we let
\(Y:= e^{2\pi ib}\), and we consider the point \(z:= q^{a-1/2}\,Y\),
which has modulus \(q^{a-1/2}\).

By Lemma~\ref{lem:coeff}, the \(k\)-th Laurent term of \(L_q\) at such a point has
absolute value \(P(q)\,q^{k^2/2+(a-1/2)k}\). Multiplying by
\(q^{(a-1/2)^2/2}\) completes the square in \(k\), and the further factor
\(q^{-1/24}\) converts \(P(q)\) into \(E(it)\). The product of these two
factors is \(q^{B_2(a)/2}\), where \(B_2\) is the second Bernoulli polynomial
\[
 B_2(a):= a^2-a+\tfrac16=(a-\tfrac12)^2-\tfrac1{12}.
\]
Its square \(q^{B_2(a)}\) is therefore the natural weight for \(|L_q|^2\). The same polynomial will
occur independently in a Riemann sum in Section~\ref{sec:limit}.
With this notation, we define
\begin{equation}\label{eq:Jdef}
 K_t(a,b):= q^{B_2(a)}\,|L_q(q^{a-1/2}Y)|^2\qquad {\text {\rm and}} \qquad
 J(t):=\int_0^1\!\!\int_0^1 K_t(a,b)\,db\,da.
\end{equation}
Two identities in the next lemma will play complementary roles. The
average \(J(t)\) gives \(E(it)\), while the formula for \(K_t(a,b)\) with \(a,b\)
fixed retains the shifts needed for the Rogers--Ramanujan series.

\begin{lemma}\label{lem:average}
If \(t>0\) and \(0\le a,b\le1\), then we have
\begin{equation}\label{eq:fixed}
 K_t(a,b)=E(it)^2\,\biggl|\,\sum_{k\in\ZZ}(-1)^k
     e^{-\pi t(k+a-1/2)^2}e^{2\pi i bk}\biggr|^2.
\end{equation}
Moreover, we have
\begin{equation}\label{eq:Jvalue}
 J(t)=\frac{E(it)^2}{\sqrt{2t}}.
\end{equation}
\end{lemma}
\begin{proof}
By Lemma~\ref{lem:coeff}~(2), the Laurent expansion of \(L_q\) is
\(P(q)\sum_{k\in\ZZ}(-1)^kq^{k^2/2}z^k\). We substitute \(z=q^{a-1/2}Y\)
and multiply by \(q^{B_2(a)/2}\). The elementary identity
\[
 B_2(a)+k^2+(2a-1)k=(k+a-\tfrac12)^2-\tfrac1{12}
\]
shows that the exponent of \(q\) in the \(k\)-th term is
\(\tfrac12(k+a-\tfrac12)^2-\tfrac1{24}\). Since \(q=e^{-2\pi t}\) and \(E(it)=q^{-1/24}P(q)\), we obtain
\begin{equation}\label{eq:phase}
 q^{B_2(a)/2} L_q(q^{a-1/2}Y)
 = E(it)\sum_{k\in\ZZ}(-1)^k e^{-\pi t(k+a-1/2)^2}\,Y^k.
\end{equation}
Taking the squared modulus proves \eqref{eq:fixed}.
We shall return to the unsquared identity \eqref{eq:phase} in Section~\ref{sec:rr},
where it will determine two signs.

To prove \eqref{eq:Jvalue}, we expand the squared modulus in \eqref{eq:fixed}. A pair of indices \(k,\ell\)
contributes the factor \(e^{2\pi i(k-\ell)b}\), whose integral
over \(0\le b\le1\) is one if \(k=\ell\) and zero otherwise. The series converges
absolutely and uniformly, which justifies
termwise integration. Therefore, we obtain
\[
 \frac{J(t)}{E(it)^2}
 =\sum_{k\in\ZZ}\int_0^1 e^{-2\pi t(k+a-1/2)^2}\,da
 =\int_{\RR}e^{-2\pi t x^2}\,dx.
\]
Indeed, as \(a\) runs from \(0\) to \(1\), the point \(k+a-1/2\)
traverses the unit interval centered at \(k\), and together these
intervals cover the real line with disjoint interiors. 
Equation \eqref{eq:Jvalue} follows as
the last
integral is positive and its square, in polar coordinates, is
\[
 2\pi\int_0^\infty r e^{-2\pi t r^2}\,dr=\frac1{2t}.
\]
\end{proof}

By \eqref{eq:Jvalue}, the inversion law for \(E(it)\) follows from
 \(J(t)=J(1/t)\). We shall prove
the stronger identity \(K_t(a,b)=K_{1/t}(b,a)\) by exhibiting
\(K_t\) as a limit of finite determinants which have this symmetry.

\section{A lattice determinant with two boundary parameters}\label{sec:finite}

Here we introduce the finite object whose symmetry explains modularity.
Interchanging the sides of a rectangle replaces its aspect ratio
by its reciprocal. To realize the  interchange of
\(a\) and \(b\), we use two boundary conditions of
a rectangular lattice. Throughout, we fix \(t>0\), parameters \(0\le a,b\le1\), and
positive integers \(N\) and \(M\), and we let
\[
 X:= e^{2\pi ia}\qquad {\text {\rm and}} \qquad Y:= e^{2\pi ib}.
\]

To see what the lattice must reproduce, we note that if \(q:= e^{-2\pi t}\), then
Lemma~\ref{lem:coeff}~(1) gives
\begin{equation}\label{eq:Lprod}
 L_q(q^{a-1/2}Y)=
 \prod_{j\ge0}(1-Yq^{j+a})(1-Y^{-1}q^{j+1-a}).
\end{equation}
The shifts \(a\) and \(1-a\) have a simple origin. Consider a
map \(x\mapsto e^{2\pi i\xi x}\) on the integers that acquires the factor \(X\)
after \(N\) steps. The allowed values modulo one
are \(\xi_j:=(j+a)/N\) for \(0\le j<N\), and their distances
from the two ends of the unit interval are 
\[
 N\xi_j=j+a\qquad {\text {\rm and}} \qquad N(1-\xi_{N-1-j})=j+1-a.
\]
Therefore, the two sequences of exponents in \eqref{eq:Lprod} arise from
opposite ends of a single list of values. In Section~\ref{sec:laplacian},
we define the determinant and record its symmetry, and in
Section~\ref{sec:rows} we factor it into a form that we compare
with \eqref{eq:Lprod}.

\subsection{The discrete Laplacian}\label{sec:laplacian}
We now describe the lattice and its boundary conditions.
Identifying opposite edges of an \(N\)-by-\(M\) array of unit
lattice squares gives a discrete torus with \(NM\) vertices.
We consider functions \(\phi\colon\ZZ^2\to\CC\) which satisfy the boundary conditions
\[
 \phi(x+N,y)=X\phi(x,y)\qquad {\text {\rm and}} \qquad \phi(x,y+M)=Y\phi(x,y).
\]
The two factors \(X\) and \(Y\)
are called \emph{twists}. For \(X=Y=1\) these are the usual
periodic boundary conditions. For any twists, the values on one
\(N\)-by-\(M\) array determine the function, and so these functions
form a complex vector space of dimension \(NM\).

\begin{figure}[htbp]
\centering
\begin{tikzpicture}[x=.43cm,y=.43cm,font=\small]
 \begin{scope}
  \draw[step=1,gray!68,thin] (0,0) grid (5,3);
  \draw[cellrule,thick] (0,0) rectangle (5,3);
  \draw[<->] (0,-.65)--(5,-.65) node[midway,below] {\(N,\ X\)};
  \draw[<->] (-.65,0)--(-.65,3) node[midway,left] {\(M,\ Y\)};
 \end{scope}
 \draw[<->,thick] (6.0,1.5)--(8.15,1.5) node[midway,above] {\(\scriptstyle x\leftrightarrow y\)};
 \begin{scope}[shift={(12,-1)}]
  \draw[step=1,gray!68,thin] (0,0) grid (3,5);
  \draw[cellrule,thick] (0,0) rectangle (3,5);
  \draw[<->] (0,-.65)--(3,-.65) node[midway,below] {\(M,\ Y\)};
  \draw[<->] (-.65,0)--(-.65,5) node[midway,left] {\(N,\ X\)};
 \end{scope}
\end{tikzpicture}
\caption{The same periodic rectangle with the two coordinates exchanged.
Each label gives the period length and the twist acquired on walking
that period. Identifying opposite edges leaves \(NM\) lattice points.}
\label{fig:swap}
\end{figure}
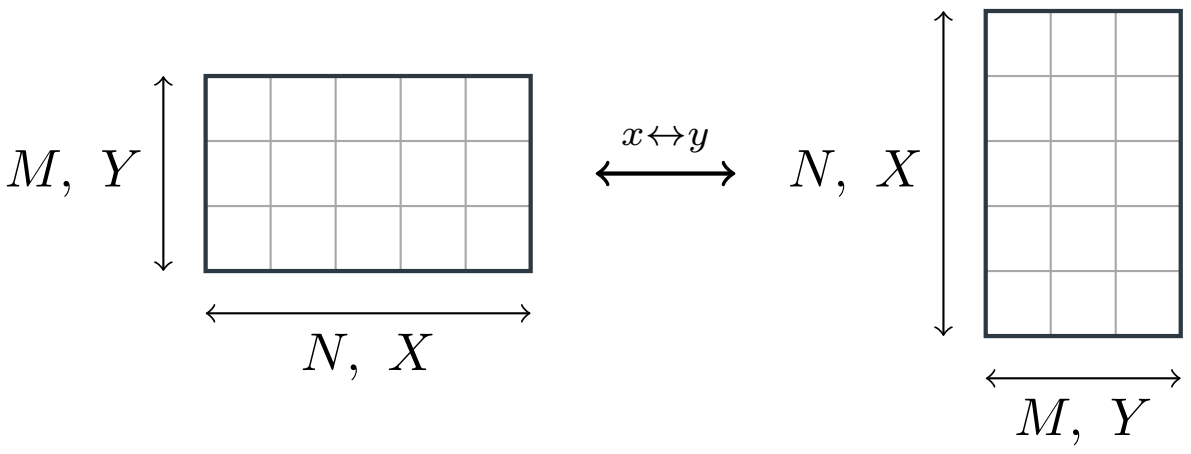

The \emph{discrete Laplacian} takes four times the value of a function at a vertex
and subtracts its values at the four neighboring vertices. It preserves the
boundary conditions, and its eigenfunctions are easy to describe.
Consider a function of the form \(\phi_{u,v}(x,y):= u^xv^y\).
It obeys the boundary conditions exactly when \(u^N=X\) and \(v^M=Y\),
and the Laplacian multiplies it by \(4-u-u^{-1}-v-v^{-1}\). There are
\(NM\) such pairs \((u,v)\). Distinct pairs
give functions which are orthogonal for the Hermitian inner product that sums
\(\phi\overline{\psi}\) over the array, since summing over a
coordinate in which the pairs differ gives a geometric sum of roots of
unity that vanishes. These \(NM\) functions therefore form a basis of eigenfunctions.

The determinant of the Laplacian with twists \(X\) and \(Y\) is the product
of its eigenvalues, namely
\begin{equation}\label{eq:det}
 D_{N,M}(X,Y):=\prod_{u^N=X}\ \prod_{v^M=Y}
     (4-u-u^{-1}-v-v^{-1}).
\end{equation}
We only make use of this product, and so the reader may
take \eqref{eq:det} as the definition of \(D_{N,M}(X,Y)\).
Exchanging the coordinates as in Figure~\ref{fig:swap} permutes the
factors, and so we have the symmetry
\begin{equation}\label{eq:swap}
 D_{N,M}(X,Y)=D_{M,N}(Y,X).
\end{equation}
This identity is the source of the modular inversion laws.

\subsection{Factorization by rows}\label{sec:rows}
To compare the determinant with the product \eqref{eq:Lprod} for \(L_q\), we fix
a horizontal frequency (that is, a value of \(u\)) and take the product over all vertical
frequencies. We refer to the \(M\) factors in \eqref{eq:det} with a fixed
\(u\) as a {\it row}. The \(N\)-th roots of \(X\) are
\(u_j:= e^{2\pi i(j+a)/N}\) for \(0\le j<N\), and the row of \(u_j\)
consists of the factors
\[
 4-2\cos\!\left(\frac{2\pi(j+a)}{N}\right)-v-v^{-1}\qquad(v^M=Y).
\]
To evaluate the product of these factors, we express the first two terms as a hyperbolic cosine.
The identity \(\cosh(2s)=1+2\sinh^2s\) gives
\(4-2\cos(2\pi x)=2+4\sin^2(\pi x)=2\cosh f(x)\), where
\begin{equation}\label{eq:f}
 f(x):= 2\arsinh(\sin\pi x)\qquad(0\le x\le1).
\end{equation}
Accordingly, for the row of \(u_j\) we let
\[
 s_j:= f\!\left(\frac{j+a}{N}\right)\qquad(0\le j<N).
\]
We note that \(s_j\ge0\).
Since the roots of \(v+v^{-1}=2\cosh s_j\) are \(e^{s_j}\)
and \(e^{-s_j}\), the product along the row can be evaluated
by factoring \(v^M-Y\).

\begin{lemma}\label{lem:row}
With the preceding notation, we have
\begin{equation}\label{eq:row}
 D_{N,M}(X,Y)=\exp\!\biggl(M\sum_{j=0}^{N-1}s_j\biggr)
     \prod_{j=0}^{N-1}\lvert1-Ye^{-Ms_j}\rvert^2 .
\end{equation}
\end{lemma}
\begin{proof}
The row of \(u_j\) consists of the factors
\[
 2\cosh s_j-v-v^{-1}
   =e^{s_j}(1-ve^{-s_j})(1-v^{-1}e^{-s_j}),
\]
where \(v\) runs over the \(M\)-th roots of \(Y\).
The polynomial \(z^M-Y\) is the product of the factors \(z-v\). Replacing
\(z\) by \(1/z\) and multiplying by \(z^M\) gives the identity
\[
 \prod_{v^M=Y}(1-vz)=1-Yz^M.
\]
The inverses of these roots are the \(M\)-th roots of \(Y^{-1}\),
and so the product along the row is
\[
 e^{Ms_j}(1-Ye^{-Ms_j})(1-Y^{-1}e^{-Ms_j})
 =e^{Ms_j}\lvert1-Ye^{-Ms_j}\rvert^2 .
\]
We have used the fact that \(|Y|=1\) and that \(e^{-Ms_j}\) is real.
Multiplying over all the rows proves \eqref{eq:row}, including the case
where \(s_j=0\) and \(Y=1\), in which both sides vanish.
\end{proof}

The Laurent product is now visible.
Since \(f(x)\sim 2\pi x\) as \(x\to0^+\), for each fixed \(j\) we have
\(e^{-Ms_j}\to q^{j+a}\) as \(N\to\infty\) with \(M/N\to t\).
At the other end of the product, the corresponding limit is
\(q^{j+1-a}\). These are precisely the factors in \eqref{eq:Lprod}.
It remains to determine
the contribution of the exponential prefactor, and to show that the
remaining rows have a uniformly negligible effect. We carry this out in the next section.

\section{The determinant limit and the proof of Theorem~\ref{thm:durfee}}\label{sec:limit}

Here we let \(N,M\to\infty\) with \(M/N\to t>0\), and we show
that a suitable normalization of the determinant converges to the
function \(K_t(a,b)\) of Section~\ref{sec:coeff}. The symmetry
\eqref{eq:swap} passes to the limit, and this gives
Theorem~\ref{thm:durfee}. The proof has two analytic ingredients, which
correspond to the two factors in  \eqref{eq:row}. The
exponential prefactor is controlled by a Riemann sum with a boundary
correction (see Section~\ref{sec:EM}), and the product is controlled by a
uniform tail estimate (see Section~\ref{sec:uniform}). We then deduce the
theorem in Section~\ref{sec:inversion}. Throughout, we let
\[
 I:=\int_0^1 f(x)\,dx,
\]
where \(f\) is the function defined in \eqref{eq:f}.

\subsection{A Riemann sum with a boundary term}\label{sec:EM}
The exponent in \eqref{eq:row} is \(M\) times the sum of the \(s_j\), and
this sum is \(N\) times a Riemann sum for the integral \(I\). The leading term of the exponent is therefore \(MNI\), which depends only on the
area of the rectangle, and so removing it preserves the symmetry under
exchange of the sides. The term of order \(1/N\) in the Riemann sum
survives multiplication by \(M\), and it supplies precisely the
Bernoulli polynomial in \eqref{eq:Jdef}. The next result,
Euler--Maclaurin summation, plays a key role.
We include its short proof for completeness.

\begin{lemma}\label{lem:boundary}
As \(N\to\infty\), uniformly in \(0\le a\le1\), we have
\begin{equation}\label{eq:boundary}
 \sum_{j=0}^{N-1}f\!\left(\frac{j+a}{N}\right)
       =NI-\frac{2\pi}{N}B_2(a)+O(N^{-2}).
\end{equation}
\end{lemma}
\begin{proof}
We divide \([0,1]\) into the \(N\) cells \([j/N,(j+1)/N]\), and we let
\(x_j:=(j+a)/N\), which is a point of the \(j\)-th cell. For a
function \(\psi\) on \([0,1]\), we write
\[
 S_\psi:=\sum_{j=0}^{N-1}\psi(x_j)\qquad {\text {\rm and}} \qquad
 \Delta \psi:= \psi(1)-\psi(0).
\]
The idea is to compare \(S_f\) with \(NI\) by means of the Taylor expansion of
\(f\) about \(x_j\) on each cell. On the \(j\)-th cell the
mean values of \(x-x_j\) and \((x-x_j)^2/2\) are \(c/N\) and \(d/N^2\),
respectively, where
\[
 c:=\tfrac12-a\qquad {\text {\rm and}} \qquad d:=\tfrac16\big((1-a)^3+a^3\big).
\]

The function \(f\) is smooth on \([0,1]\), and so \(f'''\) is bounded.
Averaging the second order Taylor expansion of \(f\) about \(x_j\) over the
\(j\)-th cell, and then summing over \(j\), we obtain
\begin{equation}\label{eq:EM1}
 NI=S_f+\frac{c}{N}\,S_{f'}+\frac{d}{N^2}\,S_{f''}+O(N^{-2}).
\end{equation}
Indeed, the remainder in each cell average is \(O(N^{-3})\), because
\(|x-x_j|\le 1/N\), and there are \(N\) cells. In the same way, we
integrate the first order expansion of \(f'\) over each cell, and
we evaluate the integral of \(f'\) over \([0,1]\) by the fundamental theorem of calculus.
This gives
\begin{equation}\label{eq:EM2}
 \Delta f=\frac1N\,S_{f'}+\frac{c}{N^2}\,S_{f''}+O(N^{-2}).
\end{equation}
Similarly, approximating \(f''\) by its value at \(x_j\) on each cell gives
\begin{equation}\label{eq:EM3}
 \Delta f'=\frac1N\,S_{f''}+O(N^{-1}).
\end{equation}
We note that \eqref{eq:EM1} sums cell averages, whereas \eqref{eq:EM2} and
\eqref{eq:EM3} sum cell integrals, which accounts for the extra factor
of \(1/N\). All of the implied constants depend only on the bound for
\(f'''\), and so these estimates are uniform in \(a\).

Eliminating \(S_{f'}\) and \(S_{f''}\) from these three relations gives
\[
 S_f=NI-c\,\Delta f+\frac{c^2-d}{N}\,\Delta f'+O(N^{-2}).
\]
A short calculation shows that \(c^2-d=\tfrac12 B_2(a)\).
Moreover, we have \(f(0)=f(1)=0\), and so \(\Delta f=0\). Finally, differentiation gives
\[
 f'(x)=\frac{2\pi\cos(\pi x)}{\sqrt{1+\sin^2(\pi x)}},
\]
and so \(\Delta f'=f'(1)-f'(0)=-4\pi\). This proves \eqref{eq:boundary}.
\end{proof}

\subsection{Uniform convergence in the boundary parameters}\label{sec:uniform}
We now normalize the determinant by the contribution of its area, and we
prove that the normalized determinants converge. The convergence must be
uniform in the boundary parameters, because we shall evaluate the limit at
specific parameters and also integrate over all of them.
For \(0\le a,b\le1\), we let
\begin{equation}\label{eq:C}
 K_{N,M}(a,b):= e^{-MNI}D_{N,M}(e^{2\pi ia},e^{2\pi ib}).
\end{equation}
The symmetry \eqref{eq:swap} of the determinant gives
\begin{equation}\label{eq:both}
 K_{N,M}(a,b)=K_{M,N}(b,a).
\end{equation}
Our goal is to show that \(K_{N,M}\) converges to the function \(K_t\)
defined in \eqref{eq:Jdef}.

There is a substantial literature on these determinants. Nash and
O'Connor \cite{NashOConnor} used the interchange of the lattice directions
to study modular symmetry, and the square lattice product occurs in
Ivashkevich, Izmailian, and Hu \cite[(4), (11)]{IIH}. For asymptotics
at a fixed nontrivial twist, see Friedli
\cite[Theorems~1.1--1.2]{Friedli} and Kenyon, Sun, and Wilson \cite[Theorem~1]{KSW}. Sachs and Wipf
\cite[(83) and the following display]{SachsWipf} evaluated the
corresponding continuum average in terms of Dedekind's eta-function.
Here we require an estimate that remains valid as the twists vary,
even through the trivial twist \(X=Y=1\), where the determinant vanishes.
For completeness,  we give a proof.

\begin{proposition}\label{prop:limit}
As \(N\to\infty\) with \(M/N\to t>0\), the functions
\(K_{N,M}(a,b)\) converge uniformly on the unit square \(0\le a,b\le1\) to
\(K_t(a,b)\). Consequently, for all \(t>0\) and \(0\le a,b\le1\), we have
\begin{equation}\label{eq:reciprocal}
 K_t(a,b)=K_{1/t}(b,a)\qquad {\text {\rm and}} \qquad J(t)=J(1/t).
\end{equation}
\end{proposition}
\begin{proof}
We let \(q:= e^{-2\pi t}\) and \(Y:= e^{2\pi ib}\). By Lemma~\ref{lem:row}, we have
\begin{equation}\label{eq:twofactors}
 K_{N,M}(a,b)=\exp\!\biggl(M\sum_{j=0}^{N-1}s_j-MNI\biggr)
     \prod_{j=0}^{N-1}\lvert1-Ye^{-Ms_j}\rvert^2 .
\end{equation}
We treat the two factors in turn, and give the proof in four steps.

\smallskip
\noindent
{\it Step 1: The exponential factor.}
By Lemma~\ref{lem:boundary}, we have
\[
 M\sum_{j=0}^{N-1}s_j-MNI
   =-2\pi\,\frac{M}{N}\,B_2(a)+O\!\left(\frac{M}{N^2}\right),
\]
which tends to \(-2\pi t B_2(a)\) uniformly in \(a\). Exponentiating, we find that the first factor in
\eqref{eq:twofactors} converges uniformly to \(q^{B_2(a)}\), which is the weight
in \eqref{eq:Jdef}.

\smallskip
\noindent
{\it Step 2: The rows near the two ends.}
We next consider the factors \(\lvert1-Ye^{-Ms_j}\rvert^2\) for a fixed number
of indices \(j\) at either end of the range \(0\le j<N\). At the left end,
since \(f(0)=0\) and \(f'(0)=2\pi\), we have
\(Ms_j\to2\pi t(j+a)\) for each fixed \(j\), uniformly in \(a\), and so
\(e^{-Ms_j}\to q^{j+a}\).
At the right end, the symmetry \(f(1-x)=f(x)\) gives
\(s_{N-1-j}=f((j+1-a)/N)\), and so \(e^{-Ms_{N-1-j}}\to q^{j+1-a}\)
with the same uniformity.
Since \(\lvert1-Yr\rvert=\lvert1-Y^{-1}r\rvert\) for real \(r\),
the factors at the right end may be written
with \(Y^{-1}\) in place of \(Y\). The expected limit of the product in
\eqref{eq:twofactors} is therefore
\begin{equation}\label{eq:endprod}
 \biggl|\,\prod_{j\ge0}(1-Yq^{j+a})(1-Y^{-1}q^{j+1-a})\biggr|^2.
\end{equation}

\smallskip
\noindent
{\it Step 3: The remaining rows.}
To justify the limit, we show that the rows away from the
ends contribute a factor that is uniformly close to one.
Uniformity near the trivial twist requires an absolute estimate, rather
than a relative one, since a factor at one end may vanish there.
We fix a positive integer \(\ell\), and we truncate to the first
and last \(\ell\) rows.
The quotient \(f(x)/\min(x,1-x)\)
is positive on \((0,1)\),
and extends continuously to both endpoints with value \(2\pi\).
Therefore, there is a constant \(c_0>0\) for which \(f(x)\ge c_0\min(x,1-x)\) on \([0,1]\).
Since \((j+a)/N\ge j/N\) and \(1-(j+a)/N\ge(N-1-j)/N\), this gives
\(s_j\ge(c_0/N)\min(j,N-1-j)\). We let \(\delta:= c_0t/2\).
For sufficiently large \(N\), we have \(M/N\ge t/2\), and so
\[
 r_j:= e^{-Ms_j}\le e^{-\delta\min(j,N-1-j)}.
\]
Each value of the minimum occurs at most twice, and so for \(N>2\ell\) we obtain
\[
 \sum_{\ell\le j<N-\ell}r_j\le\frac{2e^{-\delta \ell}}{1-e^{-\delta}} .
\]

To pass from sums to products, we make use of the elementary inequality
\[
 \biggl|\,\prod_\nu(1+z_\nu)-1\biggr|
   \le\prod_\nu(1+|z_\nu|)-1
   \le\exp\!\biggl(\sum_\nu |z_\nu|\biggr)-1,
\]
which holds for every finite collection of complex numbers \(z_\nu\).
We apply it with \(z_j:= |1-Yr_j|^2-1\), which satisfies
\(|z_j|\le 3r_j\) because \(0\le r_j\le1\). It follows that the product over the
middle rows \(\ell\le j<N-\ell\) differs from one by
\(O(e^{-\delta \ell})\), where the implied constant depends only on \(t\).
This estimate is uniform in \(a\) and \(b\), and in all sufficiently
large \(N\). The same inequality with \(\ell=0\) shows that the product over
any subset of the rows is bounded, with the same uniformity. Therefore,
discarding the middle rows changes the full product by \(O(e^{-\delta\ell})\).
The tails of the infinite product in \eqref{eq:endprod} are controlled in the same way,
since \(q^{j+a}\) and \(q^{j+1-a}\) are at most \(q^j\).

We now conclude as follows. Given \(\varepsilon>0\), we first choose \(\ell\)
so that both truncation errors are at most \(\varepsilon\). By Step~2, the
product of the \(2\ell\) retained factors is then within \(\varepsilon\) of its
limit for all sufficiently large \(N\), uniformly in \(a\) and \(b\).
Therefore, the product in \eqref{eq:twofactors} converges uniformly
to \eqref{eq:endprod}.

\smallskip
\noindent
{\it Step 4: Conclusion.}
By \eqref{eq:Lprod}, the expression in \eqref{eq:endprod} is
\(|L_q(q^{a-1/2}Y)|^2\). Combining this with Step~1, we find that
\(K_{N,M}(a,b)\to K_t(a,b)\) uniformly on the unit square.
To deduce \eqref{eq:reciprocal}, we fix \(t>0\) and we choose any sequence of
rectangles with \(N,M\to\infty\) and \(M/N\to t\). Then we have \(N/M\to1/t\),
and so the convergence just proved gives both
\[
 K_{N,M}(a,b)\to K_t(a,b)\qquad {\text {\rm and}} \qquad K_{M,N}(b,a)\to K_{1/t}(b,a).
\]
By \eqref{eq:both} the two limits agree, which is the first identity in
\eqref{eq:reciprocal}. Integrating it over the unit square, and interchanging
the names of the two variables of integration, gives \(J(t)=J(1/t)\).
\end{proof}

\subsection{Inversion of the Durfee series}\label{sec:inversion}
We now solve Andrews's problem.
The second identity in \eqref{eq:reciprocal} gives the inversion law
on the positive imaginary axis, and analytic continuation then gives it on all of \(\HH\).
We set aside the first identity in \eqref{eq:reciprocal} until Section~\ref{sec:rr}.

\begin{proof}[Proof of Theorem~\ref{thm:durfee}]
By Lemma~\ref{lem:average} and Proposition~\ref{prop:limit}, for \(t>0\) we have
\[
 \frac{E(it)^2}{\sqrt{2t}}=J(t)=J(1/t)
      =\frac{E(i/t)^2}{\sqrt{2/t}} .
\]
The terms of the Durfee sum \eqref{eq:durfee} are positive for \(q=e^{-2\pi t}\),
and so \(E(it)\) and \(E(i/t)\) are positive.
Taking positive square roots therefore gives
\begin{equation}\label{eq:axis}
 E(i/t)=t^{-1/2}E(it)\qquad(t>0).
\end{equation}
This is the inversion law in \eqref{eq:scalar} for \(\tau=it\).

To extend it to \(\HH\), we first show that \(E\) is holomorphic there.
For \(|q|\le r<1\) we have
\(\lvert(q)_n\rvert\ge\prod_{j\ge1}(1-r^j)>0\), uniformly in \(n\).
Comparison with \(\sum_{n\ge0}r^{n^2}\) proves that the three sums in
\eqref{eq:three} and \eqref{eq:GH} converge uniformly on compact subsets of \(|q|<1\). In particular,
\(E\), \(g\), and \(h\) are holomorphic on \(\HH\).
Next, the map \(\tau\mapsto-1/\tau\) preserves \(\HH\), and \(-i\tau\)
lies in the right half-plane, where the square root has a holomorphic
branch which is positive on the positive real axis. Hence both sides of the
inversion law in \eqref{eq:scalar} are holomorphic on \(\HH\). They agree on
the positive imaginary axis by \eqref{eq:axis}, and so they agree
everywhere by the identity theorem. Substituting the definition of
\(E\) gives \eqref{eq:inversion}. Finally, \(P(e^{2\pi i\tau})\) has period one, and so translation
multiplies \(E(\tau)=e^{-2\pi i\tau/24}P(e^{2\pi i\tau})\) by the factor \(e^{-\pi i/12}\).
\end{proof}

\section{Schur's recurrence and the two shifts}\label{sec:schur}

We turn to the Rogers--Ramanujan series.
The symmetry \(K_t(a,b)=K_{1/t}(b,a)\) interchanges a shift in a
Gaussian with a phase in its Fourier expansion. To apply it to
\(G\) and \(H\), we express these series in terms of shifted
Gaussians, and we must identify the shifts. Both tasks are accomplished by a
finite recurrence that occurs in
Schur's proof of the Rogers--Ramanujan identities, at the stage
where it yields alternating sums. We shall need
only this part of his proof. The subsequent step, in which Jacobi's triple product
identity converts the alternating sums into the Rogers--Ramanujan products, plays no role here.
In Section~\ref{sec:schurrec} we prove Schur's
formula, and in Section~\ref{sec:schurlimit} we pass to the limit and read
off the normalizations in \eqref{eq:F}.

\subsection{Schur's finite recurrence}\label{sec:schurrec}
We approximate \(G\) and \(H\) by polynomials that satisfy a three-term
recurrence, and we then solve this recurrence in closed form.
Fix \(0<q<1\). For \(\epsilon\in\{0,1\}\) and \(L\ge1\), let \(X_L^{(\epsilon)}\)
be the generating polynomial for partitions with gaps at least two
and all parts in the interval \([1+\epsilon,L-1]\). Each nonempty
partition enters as soon as \(L\) exceeds its largest part, and
the empty partition is always present. By Section~\ref{sec:gaps},
as \(L\to\infty\) these polynomials increase to
\(G(q)\) when \(\epsilon=0\), and to \(H(q)\) when \(\epsilon=1\).

We keep \(\epsilon\) fixed
for the moment, and we abbreviate \(X_L^{(\epsilon)}\) to \(X_L\).
If the largest allowed part \(L-1\) occurs, then removing it leaves a partition with
parts at most \(L-3\). Otherwise all parts are at most \(L-2\).
Consequently, for \(L\ge3\) we have
\begin{equation}\label{eq:rec}
  X_L=X_{L-1}+q^{L-1}X_{L-2},
\end{equation}
with the initial values
\[
  X_1=1\qquad {\text {\rm and}} \qquad X_2=1+(1-\epsilon)q.
\]
Schur \cite{Schur} solved this recurrence in terms of the
Gaussian polynomials, which are also called \(q\)-binomial
coefficients. For integers \(0\le k\le L\), they are defined by
\[
 \qb{L}{k}_q:=\frac{(q)_L}{(q)_k(q)_{L-k}},
\]
and we let \(\qb{L}{k}_q:=0\) if \(k<0\) or \(k>L\). For \(L\ge1\) and every
integer \(k\), they satisfy two analogues of Pascal's rule, namely
\begin{equation}\label{eq:pascal1}
 \qb{L}{k}_q=\qb{L-1}{k-1}_q+q^k\qb{L-1}{k}_q
\end{equation}
and
\begin{equation}\label{eq:pascal2}
 \qb{L}{k}_q=\qb{L-1}{k}_q+q^{L-k}\qb{L-1}{k-1}_q .
\end{equation}
Both follow by taking common denominators, and in the cases \(k\le0\) and \(k\ge L\)
they follow from the zero convention.
The alternation of signs in Schur's formula allows the two terms of
\eqref{eq:rec} to be recovered by cancellation.

\begin{lemma}\label{lem:schur}
If \(L\ge1\), then we have
\begin{equation}\label{eq:schur}
 X_L=\sum_{j\in\ZZ}(-1)^j q^{e_j}\qb{L}{k_j}_q,
\end{equation}
where the exponents \(e_j\) and the indices \(k_j\), which depend on \(L\), are
\[
 e_j:=\frac{j(5j+1+2\epsilon)}2\qquad {\text {\rm and}} \qquad
 k_j:=\left\lfloor\frac{L-5j-\epsilon}{2}\right\rfloor .
\]
\end{lemma}
\begin{proof}
Only finitely many terms in \eqref{eq:schur} are nonzero, since
\(\qb{L}{k_j}_q\) vanishes unless \(0\le k_j\le L\). We denote the sum in
\eqref{eq:schur} by \(\widetilde X_L\), and we show that
\(\widetilde X_L\) has the same initial values as \(X_L\) and satisfies the same
recurrence. For \(L=1\) and \(L=2\), only the term \(j=0\)
is nonzero, and it gives \(\widetilde X_1=1\) and \(\widetilde X_2=1+(1-\epsilon)q\).

Now suppose that \(L\ge3\). We fix \(j\), we let \(k:= k_j\), and we compute the
contribution of the index \(j\) to
\(\widetilde X_L-\widetilde X_{L-1}-q^{L-1}\widetilde X_{L-2}\),
suppressing the common factor \((-1)^j q^{e_j}\). There are two cases,
according to the parity of \(L-5j-\epsilon\).

If \(L-5j-\epsilon=2k\) is even, then the lower indices of the Gaussian
polynomials for \(L-1\) and \(L-2\) are both \(k-1\).
By \eqref{eq:pascal1} for \(L\), the contribution is
\[
 \qb{L}{k}_q-\qb{L-1}{k-1}_q-q^{L-1}\qb{L-2}{k-1}_q
       =q^k\qb{L-1}{k}_q-q^{L-1}\qb{L-2}{k-1}_q ,
\]
and by \eqref{eq:pascal2} for \(L-1\) this equals \(q^k\qb{L-2}{k}_q\).
If \(L-5j-\epsilon=2k+1\) is odd, then these two lower indices are \(k\) and \(k-1\).
By \eqref{eq:pascal2} for \(L\), the contribution is
\[
 \qb{L}{k}_q-\qb{L-1}{k}_q-q^{L-1}\qb{L-2}{k-1}_q
       =q^{L-k}\qb{L-1}{k-1}_q-q^{L-1}\qb{L-2}{k-1}_q ,
\]
and by \eqref{eq:pascal1} for \(L-1\) this equals \(q^{L-k}\qb{L-2}{k-2}_q\).

These contributions cancel in pairs. Indeed, suppose that the index
\(j\) is in the even case, with \(L-5j-\epsilon=2k\). Then the index \(j-1\)
is in the odd case, since \(L-5(j-1)-\epsilon=2k+5\), and its lower index is
\(k_{j-1}=k+2\). Its contribution is therefore
\(q^{L-k-2}\qb{L-2}{k}_q\), which involves the same Gaussian polynomial as
the contribution \(q^k\qb{L-2}{k}_q\) of the index \(j\). Restoring the suppressed
factors, we find that the powers of \(q\) agree because
\[
 e_j-e_{j-1}=5j+\epsilon-2=L-2k-2,
\]
and the signs \((-1)^j\) and \((-1)^{j-1}\) are opposite. Every index is
in exactly one of the two cases, and the map \(j\mapsto j-1\) matches the
indices in the even case with those in the odd case. Hence all of the contributions
cancel, which gives
\(\widetilde X_L=\widetilde X_{L-1}+q^{L-1}\widetilde X_{L-2}\).
By induction, we have \(\widetilde X_L=X_L\) for all \(L\ge1\).
\end{proof}

\begin{remark}
This cancellation explains the number \(5\). To pair an
index in the even case with one in the odd case, the lower index must
increase by \(2\), and \(5\) is the unique odd increment of \(2k\) that
accomplishes this, since \(\lfloor(2k+5)/2\rfloor=k+2\).
\end{remark}

\subsection{The limiting series}\label{sec:schurlimit}
We now let \(L\to\infty\) in Schur's formula. This expresses \(G\) and
\(H\) as products of \(P\) with alternating sums whose exponents are
quadratic in \(j\). Completing the square gives both
the fractional powers of \(q\) in \eqref{eq:F} and the shifted Gaussians that we seek.

For each fixed \(j\), both \(k_j\) and \(L-k_j\) tend to infinity with \(L\).
Consequently, we have \(\qb{L}{k_j}_q\to1/(q)_\infty\), where
\((q)_\infty:=\prod_{j\ge1}(1-q^j)\), and \(1/(q)_\infty=P(q)\) by \eqref{eq:euler}. The same quantity bounds
every Gaussian polynomial in \eqref{eq:schur}. Indeed, we have
\((q)_L/(q)_{L-k}\le1\) for \(0\le k\le L\), and so
\(\qb{L}{k}_q\le1/(q)_k\le1/(q)_\infty\). The series
\(\sum_{j\in\ZZ}q^{e_j}\) converges, and so dominated convergence applied to \eqref{eq:schur} gives
\begin{equation}\label{eq:bilateralG}
 G(q)=P(q)\sum_{j\in\ZZ}(-1)^j q^{j(5j+1)/2}
\end{equation}
and
\begin{equation}\label{eq:bilateralH}
 H(q)=P(q)\sum_{j\in\ZZ}(-1)^j q^{j(5j+3)/2}.
\end{equation}
Schur's recurrence has introduced the modulus \(5\) in the
exponents without changing the argument \(q\).

We now complete the square. For \(s\in\{1,3\}\), we have
\[
 \frac{j(5j+s)}2+\frac{s^2}{40}=\frac{(10j+s)^2}{40}.
\]
Moreover, the number \(s^2/40-1/24\) equals \(-1/60\) for \(s=1\), and it
equals \(11/60\) for \(s=3\). In view of the factor \(q^{-1/24}\) in the
definition of \(E\), this accounts for the powers of \(q\) in \eqref{eq:F}.
To state the result, we let \(q:= e^{-2\pi t}\) with \(t>0\), and for \(s\in\{1,3\}\) we let
\[
 \Theta_s(t):=\sum_{j\in\ZZ}(-1)^j e^{-\pi t(10j+s)^2/20}.
\]
Then \eqref{eq:bilateralG} and \eqref{eq:bilateralH} are equivalent to
the factorization
\begin{equation}\label{eq:B}
 \bF(it)=E(it)\colvec{\Theta_1(t)}{\Theta_3(t)}.
\end{equation}

The sums \(\Theta_s\) are shifted Gaussian sums of the kind that appear in
Lemma~\ref{lem:average}. Indeed, since \((10j+s)^2/20=5(j+s/10)^2\), comparison with
\eqref{eq:fixed} shows that
\begin{equation}\label{eq:twists}
 K_{5t}\bigl(\tfrac12+\tfrac{s}{10},0\bigr)=E(5it)^2\,\Theta_s(t)^2
 \qquad(s=1,3).
\end{equation}
In other words, Schur's recurrence has selected the boundary parameters
\((a,b)=(3/5,0)\) and \((4/5,0)\) on a rectangle of aspect ratio \(5t\).

\begin{remark}
We emphasize what has been used to obtain \eqref{eq:B}.
Schur's formula \eqref{eq:schur} is an identity between polynomials, and its proof requires only
the recurrence \eqref{eq:rec} and the two analogues of Pascal's rule.
The passage to the limit involves a single infinite product, namely \((q)_\infty\), and it enters
only through the identity \eqref{eq:euler}.
This is an identity between power series which makes no reference to modularity.
In fact, it also follows from Lemma~\ref{lem:rect} by letting \(k\to\infty\), since only the
term \(n=0\) survives in the limit.
In particular, we have used neither the Rogers--Ramanujan products nor the modularity of any
infinite product.

The alternating sums in \eqref{eq:bilateralG} and \eqref{eq:bilateralH} are theta series, and it is
well known that Jacobi's triple product identity expresses them as infinite products.
We make no use of this fact.
Instead, in Section~\ref{sec:rr} we derive the behavior of these sums under inversion from the
symmetry of the determinant, without assuming any transformation law for a theta series.
\end{remark}

\begin{remark}
Although we make no use of them, the product identities \eqref{eq:G} and \eqref{eq:H}
follow from \eqref{eq:bilateralG} and \eqref{eq:bilateralH}.
Indeed, Lemma~\ref{lem:coeff}~(2) with \(q\) replaced by \(q^5\) gives the
Laurent expansion
\[
 L_{q^5}(z)=P(q^5)\sum_{k\in\ZZ}(-1)^kq^{5k^2/2}z^k.
\]
Letting \(z:= q^{s/2}\) for \(s\in\{1,3\}\), and comparing with
\eqref{eq:bilateralG} and \eqref{eq:bilateralH}, we obtain
\[
 G(q)=\frac{P(q)}{P(q^5)}\,L_{q^5}(q^{1/2})\qquad {\text {\rm and}} \qquad
 H(q)=\frac{P(q)}{P(q^5)}\,L_{q^5}(q^{3/2}).
\]
By Lemma~\ref{lem:coeff}~(1), the factors of \(L_{q^5}(q^{s/2})\) are
\(1-q^{5j+(5\pm s)/2}\) for \(j\ge0\). By \eqref{eq:euler},
the quotient \(P(q)/P(q^5)\) is the product of the factors \((1-q^m)^{-1}\)
over the positive \(m\) that are not divisible by \(5\). Canceling the
common factors gives both identities.
\end{remark}

\section{Reciprocity and the proof of Theorem~\ref{thm:RR}}\label{sec:rr}

Here we prove Theorem~\ref{thm:RR}. In view of
\eqref{eq:B}, it suffices to determine how \(\Theta_1\) and \(\Theta_3\)
transform under \(t\mapsto1/t\), since Theorem~\ref{thm:durfee} gives the
behavior of \(E\).
The classical tool for this purpose is Poisson summation. We do not use it.
Instead, we show that the required formula is again a consequence of the symmetry of the determinant.
There is one apparent obstacle. The determinant
values in \eqref{eq:twists} involve the partition factor at \(5it\),
whereas \eqref{eq:B} requires its value at \(it\). The average \(J\)
removes this obstacle. Indeed, dividing \(K\) by \(J\) cancels the partition
factor altogether, and what remains is a symmetric identity between
shifted Gaussian sums (see Section~\ref{sec:gauss}). Evaluating it at
the two boundary parameters selected by Schur's recurrence gives the
inversion matrix (see Section~\ref{sec:matrix}), and
Theorem~\ref{thm:durfee} then restores the correct partition factor
(see Section~\ref{sec:proofRR}).

\subsection{Reciprocity for a shifted Gaussian}\label{sec:gauss}
We first isolate the identity between Gaussian sums. The idea is to divide
\(K\) by its average \(J\), which cancels the partition factor, and then to
apply the symmetry in Proposition~\ref{prop:limit}.
For \(x>0\) and \(0\le a,b\le1\), Lemma~\ref{lem:average} gives
\begin{equation}\label{eq:divide}
 \frac{K_x(a,b)}{J(x)}
  =\sqrt{2x}\;\biggl|\,\sum_{j\in\ZZ}(-1)^j
       e^{-\pi x(j+a-1/2)^2} e^{2\pi ibj}\biggr|^2.
\end{equation}
On the other hand, Proposition~\ref{prop:limit} gives
\begin{equation}\label{eq:quotsym}
 \frac{K_x(a,b)}{J(x)}=\frac{K_{1/x}(b,a)}{J(1/x)} .
\end{equation}
After the interchange of \(a\) and \(b\), the shift \(a-1/2\) occurs
in a complex exponential rather than in a Gaussian. For \(b=0\) the resulting identity
admits the following real form.

\begin{lemma}\label{lem:shift}
If \(x>0\) and \(-1/2<v<1/2\), then we have
\begin{equation}\label{eq:shift}
 \sqrt{x}\sum_{j\in\ZZ}(-1)^j e^{-\pi x(j+v)^2}
 =\sum_{\substack{u\in\ZZ\\u\ {\rm odd}}}
       e^{-\pi u^2/(4x)}\cos(\pi uv).
\end{equation}
\end{lemma}

\begin{proof}
We write \(A\) for the sum on the left-hand side of \eqref{eq:shift} without its factor
\(\sqrt{x}\), and we write \(B\) for the sum on the right-hand side.
We let \(a:=1/2+v\) and \(b:=0\). Then \eqref{eq:divide} shows that
the left-hand side of \eqref{eq:quotsym} equals \(\sqrt{2x}\,A^2\).
For the right-hand side of \eqref{eq:quotsym}, we apply \eqref{eq:divide}
with \((x,a,b)\) replaced by \((1/x,0,1/2+v)\). The series inside the
absolute value is then
\[
 \sum_{j\in\ZZ}(-1)^j e^{-\pi(j-1/2)^2/x}e^{2\pi i(1/2+v)j}
  = e^{\pi iv}\sum_{u\ {\rm odd}}e^{-\pi u^2/(4x)}e^{\pi iuv}
  = e^{\pi iv} B .
\]
Here the two factors \((-1)^j\) cancel, we have let \(u:=2j-1\), and the
terms with \(u\) and \(-u\) have opposite imaginary parts.
Therefore, \eqref{eq:quotsym} asserts that
\(\sqrt{2x}\,A^2=\sqrt{2/x}\,B^2\), and so we have \(|B|=\sqrt{x}\,|A|\).

It remains to show that \(A\) and \(B\) are positive. For this we return to
the identity \eqref{eq:phase}, which holds before taking absolute values.
We first apply \eqref{eq:phase} with \(t:=x\), \(a:=1/2+v\), and \(b:=0\), so that \(Y=1\).
With \(q:= e^{-2\pi x}\), its right-hand side is \(E(ix)A\), and by
\eqref{eq:Lprod} its left-hand side is a positive multiple of
\[
  \prod_{j\ge0}(1-q^{j+1/2+v})(1-q^{j+1/2-v}).
\]
This product is positive because \(|v|<1/2\). Since \(E(ix)>0\), we conclude that \(A>0\).

We next apply \eqref{eq:phase} with \(t:=1/x\), \(a:=0\), and \(b:=1/2+v\).
We let \(Q:= e^{-2\pi/x}\) and \(Y:= e^{2\pi i(1/2+v)}=-e^{2\pi iv}\).
By the computation above, the right-hand side of \eqref{eq:phase} is now
\(E(i/x)\,e^{\pi iv}B\). By \eqref{eq:Lprod}, its left-hand side is a positive multiple of
\[
 L_Q(Q^{-1/2}Y)
   =(1-Y)\prod_{j\ge1}|1-YQ^j|^2 .
\]
The infinite product is positive. Moreover, we have
\(1-Y=1+e^{2\pi iv}=e^{\pi iv}\cdot2\cos(\pi v)\), and \(\cos(\pi v)>0\) because \(|v|<1/2\).
Comparing the two sides and removing the phase \(e^{\pi iv}\), we find that \(B>0\).
This proves \eqref{eq:shift}.
\end{proof}

\begin{remark}
Formula \eqref{eq:shift} is the classical inversion formula for a theta series, which is usually
obtained by Poisson summation
for a Gaussian. We emphasize that we have not used Poisson summation.
Here its proof came from the equality \eqref{eq:swap} of two finite
products and their limits. In other words, the lattice determinant supplies the inversion formula
for these theta series in the same way that it supplies the inversion formula for \(E\) in
Theorem~\ref{thm:durfee}. We never snuck in a transformation
formula for a theta series or for an infinite product.
\end{remark}

\subsection{The inversion matrix}\label{sec:matrix}
We now apply Lemma~\ref{lem:shift} to the sums \(\Theta_1\) and
\(\Theta_3\). The lemma converts each \(\Theta_s(1/t)\) into a sum over odd
integers \(u\), and sorting these integers by their residue classes
modulo \(10\) brings back \(\Theta_1(t)\) and \(\Theta_3(t)\). The
coefficients that arise are the entries of the inversion matrix.

Fix \(s\in\{1,3\}\). By definition, we have
\(\Theta_s(1/t)=\sum_{j\in\ZZ}(-1)^je^{-\pi(5/t)(j+s/10)^2}\), and so
Lemma~\ref{lem:shift} with
\(x:=5/t\) and \(v:= s/10\) gives
\begin{equation}\label{eq:U}
 \sqrt{\frac5t}\;\Theta_s(1/t)
  =\sum_{u\ {\rm odd}}e^{-\pi t u^2/20}
                      \cos\!\left(\frac{\pi su}{10}\right).
\end{equation}
Of the five odd residue classes modulo \(10\), the class of \(5\)
contributes zero, because \(\cos(\pi su/10)\) vanishes when \(u\) is an odd
multiple of \(5\) and \(s\) is odd. The other four classes form the pairs
\(\pm1\) and \(\pm3\). For \(r\in\{1,3\}\) and \(u=10j+r\), we have
\[
 \cos\!\left(\frac{\pi s(10j+r)}{10}\right)
     =(-1)^j\cos\!\left(\frac{\pi sr}{10}\right),
\]
again because \(s\) is odd.
Thus the class of \(r\) contributes
\(\cos(\pi sr/10)\,\Theta_r(t)\) to \eqref{eq:U}, and replacing \(u\) by \(-u\) shows
that the class of \(-r\) contributes the same amount. This gives
\begin{equation}\label{eq:mix}
 \sqrt{\frac5t}\colvec{\Theta_1(1/t)}{\Theta_3(1/t)}
 =2\begin{pmatrix}
   \cos(\pi/10)&\cos(3\pi/10)\\
   \cos(3\pi/10)&\cos(9\pi/10)
   \end{pmatrix}
   \colvec{\Theta_1(t)}{\Theta_3(t)} .
\end{equation}
The entries of this matrix are the numbers \(\cos(\pi sr/10)\), and so it is symmetric.
The two positive values are
\(\cos(\pi/10)=\sin(2\pi/5)\) and
\(\cos(3\pi/10)=\sin(\pi/5)\), and the lower right entry is
\(\cos(9\pi/10)=-\cos(\pi/10)\). In particular, the minus sign in the lower right corner of
\(\Gs\) comes from \(3\cdot3=9\).

\subsection{Proof of Theorem~\ref{thm:RR}}\label{sec:proofRR}
We now assemble the pieces. The identity \eqref{eq:mix} gives the inversion
law on the positive imaginary axis, and as in the proof of
Theorem~\ref{thm:durfee} we extend it to \(\HH\) by analytic continuation.
We then verify that the two matrices \(D\) and \(\Gs\) define a representation.

\begin{proof}[Proof of Theorem~\ref{thm:RR}]
We multiply \eqref{eq:mix} by \(E(it)/\sqrt5\). On the left-hand side the
scalar factor is now \(E(it)/\sqrt t\), which equals \(E(i/t)\) by \eqref{eq:axis}.
Consequently, the factorization \eqref{eq:B}, applied at both \(1/t\) and \(t\), gives
\[
 \bF(i/t)=\Gs\,\bF(it)\qquad(t>0).
\]
Both components of \(\bF\) are holomorphic on \(\HH\), as shown in the
proof of Theorem~\ref{thm:durfee}, and so the identity theorem
gives \(\bF(-1/\tau)=\Gs\,\bF(\tau)\) for all \(\tau\in\HH\). The translation law
\(\bF(\tau+1)=D\,\bF(\tau)\) follows from the definition
\eqref{eq:F}, since \(G(q)\) and \(H(q)\) have period one in \(\tau\).

It remains to verify that \(D\) and \(\Gs\) define a representation
\(\rho\) of \(\SL\), and that \(\bF\) satisfies the condition on its expansion. Since \(S\) and \(T\) generate \(\SL\), every
\(\gamma\in\SL\) can be written as a word in \(S\), \(T\), and their inverses. The
two laws above show that \(\bF(\gamma\tau)=W\,\bF(\tau)\), where \(W\) is
the corresponding word in \(\Gs\), \(D\), and their inverses. We must show
that \(W\) depends only on \(\gamma\), and not on the choice of the word.
If two words represent the same matrix \(\gamma\), then the two matrix
products agree on all of the vectors \(\bF(\tau)\). These
vectors span \(\CC^2\). Indeed, \(g\) and \(h\) are positive on the positive
imaginary axis, and their quotient is not constant, because
\(h(it)/g(it)\sim e^{-2\pi t/5}\) as \(t\to\infty\).
Thus the two matrix products are equal, and so \(\rho(\gamma):=W\) is well defined.
It is a homomorphism because concatenating words multiplies the corresponding matrices.

Finally, the components of \(\bF\) are holomorphic on \(\HH\), and their
expansions in powers of \(q^{1/60}\) have only the single negative
exponent \(-1/60\). Therefore, \(\bF\) is a weakly holomorphic vector-valued modular function.
\end{proof}

\section*{Acknowledgment}\noindent
The author thanks George Andrews for his comments on a preliminary
version of the work on the Durfee-square series.

\section*{Declaration on the use of AI}
This work is the result of human-AI collaboration.
The author initiated the project by proposing an adaptation of the
method developed in his earlier joint work with Kathrin Bringmann
\cite{BringmannOno} on the generating function for Dyson's rank
\eqref{eq:rank}, beginning with the specialization \(w=1\),
which corresponds to the Durfee square series for the partition
function. The initial objective was to solve Andrews's problem.
The project subsequently expanded to the analogous
Askey--Ehrenpreis problem for the Rogers--Ramanujan series.
The proofs were developed in collaboration with AxiomProver.
AI also assisted with the mathematical exposition and editing
of the manuscript.

AxiomProver subsequently formalized in Lean the proofs of
Theorems~\ref{thm:durfee} and \ref{thm:RR},
including all of the requisite mathematical ingredients.
The formalization includes the combinatorial arguments in
Section~\ref{sec:pictures},
Lemmas~\ref{lem:rect}, \ref{lem:coeff}, \ref{lem:average},
\ref{lem:row}, \ref{lem:boundary}, \ref{lem:schur},
and \ref{lem:shift}, and Proposition~\ref{prop:limit}.
In particular, it includes the spectral description and symmetry
of the twisted discrete Laplacian, the uniform convergence of the
normalized determinants, Schur's finite recurrence and its limiting
identities, and the derivation of the shifted Gaussian reciprocity
formula. The formalization of Theorem~\ref{thm:RR} includes the
construction of the representation \(\rho\) in
\eqref{eq:representation}, the exact transformation matrices,
holomorphy, and the required Laurent expansions.
It also includes the recovery of Dedekind's transformation laws
\eqref{eq:eta}, the inversion formula \eqref{eq:inversion},
and the Rogers--Ramanujan product identities
\eqref{eq:G} and \eqref{eq:H}.

The formalized proofs follow the lattice determinant approach
developed in this paper, without invoking Poisson summation,
the classical modular transformation laws of the Dedekind
eta-function or theta functions, or the Rogers--Ramanujan
product identities as inputs.
The formalization is unconditional, with no additional
mathematical assumptions or custom axioms beyond the standard
foundations of Lean and Mathlib.
The GitHub repository is
\begin{center}
\url{https://github.com/AxiomMath/EulerianModularity}.
\end{center}

\begingroup
\renewcommand{\bibliofont}{\normalfont\small}

\endgroup
\end{document}